\documentclass[11pt,a4paper]{article}
\usepackage[margin=27mm,headheight=15pt]{geometry}
\usepackage[T1]{fontenc}
\usepackage{lmodern,amsmath,amssymb,amsthm,mathtools,microtype,fancyhdr,xcolor}
\definecolor{navy}{RGB}{23,64,90}
\usepackage[colorlinks=true,linkcolor=navy,citecolor=navy,urlcolor=navy,
pdftitle={Increasing stability for damping recovery from multifrequency Helmholtz data}]{hyperref}
\newtheorem{theorem}{Theorem}[section]
\newtheorem{lemma}[theorem]{Lemma}
\newtheorem{corollary}[theorem]{Corollary}
\theoremstyle{remark}
\newtheorem{remark}[theorem]{Remark}
\numberwithin{equation}{section}
\newcommand{\R}{\mathbb R}
\newcommand{\C}{\mathbb C}
\newcommand{\ii}{\mathrm i}
\newcommand{\dd}{\,\mathrm d}
\newcommand{\eps}{\varepsilon}
\newcommand{\res}{\mathcal R}
\newcommand{\cA}{\mathcal A}
\newcommand{\cD}{\mathcal D}
\newcommand{\cB}{\mathcal B}
\newcommand{\ph}{\varphi}
\newcommand{\Om}{\Omega}
\newcommand{\Sig}{\Sigma}
\DeclareMathOperator{\supp}{supp}
\DeclareMathOperator{\Rea}{Re}
\DeclareMathOperator{\Ima}{Im}
\newcommand{\doilink}[1]{\href{https://doi.org/#1}{doi:\,#1}}
\allowdisplaybreaks[1]
\begin{document}
\thispagestyle{plain}
\begin{center}
{\LARGE\bfseries
Increasing stability for damping recovery\\[4pt]
from multifrequency Helmholtz data\par}

\vspace{1.2em}

{\large\bfseries Tianjiao Wang$^{1}$\par}

\vspace{0.8em}

{\small
$^{1}$Liu Bie Ju Centre for Mathematical Sciences, City University of Hong
Kong, Kowloon, Hong Kong, China.\\[6pt]
\textit{Email:}
\href{Tianjiao.Wang@cityu.edu.hk}{Tianjiao.Wang@cityu.edu.hk}\\[4pt]
\par}
\end{center}
\begin{abstract}
We study the recovery of a spatially varying damping coefficient in the
three-dimensional Helmholtz equation. A single known source generates
Dirichlet data on a sphere for all wavenumbers $0<k<K$. The damping is
uniformly positive and equals a constant outside a bounded domain where the source is
bounded away from zero. We use the measurements on an artificial boundary to determine the damping function and derive increasing stability results of the reconstruction. The proof proceeds in three steps. First, we establish a connection
between the frequency-domain scattering problem and the corresponding
time-domain damped wave equation via the Fourier transform.
  Next, differentiating the difference of the associated waves places the contrast in both the initial velocity and
the forcing term. A one-sided Carleman estimate controls the latter
through the initial trace, which allows us to derive a full-frequency stability estimate. Finally, combining quantitative
analytic continuation with a high-frequency tail estimate, we obtain
the increasing stability estimates from finite-frequency data.
\end{abstract}

\medskip

\section{Introduction}\label{sec:intro}
Write $B_R=\{x\in\R^3:|x|<R\}$. Let $\Om=B_R$ and $\Gamma=\partial B_R$. A fixed source $f$
generates the field $u=u_\sigma(x,k)$ satisfying
\begin{equation}\label{helm}
 -\Delta u-k^2u+\ii k\sigma(x)u=f(x)\quad\text{in }\R^3,\qquad k>0.
\end{equation}
The damping equals one near and outside $\Gamma$. With
$\kappa^2=k^2-\ii k$ and $\Ima\kappa>0$, we impose
\begin{equation}\label{rad}
 \lim_{r\to\infty}r(\partial_r u-\ii\kappa u)=0,\qquad r=|x|,
\end{equation}
uniformly in $x/r$. We focus on determining the damping from measurements $u_\sigma|_{\Gamma}$ for $0<k<K$ when the same source is used
at every wavenumber.


For the Helmholtz equation in homogeneous medium, in
\cite{CIL}, the authors combined quantitative analytic continuation with observability inequality of the wave equation to derive an increasing stability of inverse source problem from the multi-frequency data. The similar results are given for acoustic scatting with attenuation \cite{IL} or inhomogeneous acoustic medium \cite{LZZ}.
For elastic and electromagnetic sources, in \cite{BLZ}, the authors
obtained estimates with a Lipschitz data term and a high-frequency
remainder for both continuous and discrete frequency sets.

Increasing stability also holds for coefficient recovery. In \cite{BZZ}, an increasing stability result of recovering a Schr\"odinger potential from
multi-wavenumber near-field or far-field data in two and three
dimensions is given. In \eqref{helm}, the unknown coefficient is multiplied by
$\ii k$, and the same source generates every measurement.
The closest comparison is the variable-damping model in \cite{WXYZ}, where the unknown source acts as the
initial velocity. Recovering the damping requires one more time
derivative, which changes the frequency weights in the data and
the regularity needed to bound the high-frequency remainder.

A key step in establishing the full-frequency stability estimate
is to control the initial velocity of the differentiated wave
by boundary observations. Since the unknown damping contrast
appears in both the initial velocity and the forcing term,
we employ a Carleman estimate with an initial trace to absorb
the contribution of the forcing term.
Such Carleman estimates for wave equations have been developed
by Baudouin, de Buhan and Ervedoza \cite{BdBE}.
Liu \cite{Liu} also employed Carleman estimates to recover
the damping coefficient and initial data simultaneously from
a single time-domain boundary measurement.
In the present work, since the observation sphere is an interior
surface of the whole-space problem, we retain the lateral boundary
terms in the Carleman estimate. By choosing a weight function
that attains its temporal maximum at $t=0$, we obtain a factor
of order $s^{-1/2}$ for the weighted forcing term and a factor
of order $s^{1/2}$ for the weighted initial velocity, where $s$
is the Carleman parameter. This allows us to absorb the forcing
term into the initial trace term and derive the desired
observability inequality.

\paragraph{Admissible coefficients and source.}
Fix $0<\rho<R$, an open set $D$ with $\overline D\subset B_\rho$, $0<\sigma_*\le 1$,
$M\ge 1$, $F\ge 1$ and $f_*>0$. We consider the class
\begin{equation}\label{class}
 \cA=\left\{\sigma\in C^\infty(\R^3;\R):
 \ \sigma\ge\sigma_*,\quad
 \|\sigma\|_{W^{2,\infty}(\R^3)}\le M,\quad
 \sigma=1\ \text{in }\R^3\setminus D\right\}.
\end{equation}
The known real-valued source satisfies
\begin{equation}\label{src}
 f\in H^3(\R^3),\qquad \supp f\subset\overline B_\rho,\qquad
 \|f\|_{H^3(\R^3)}\le F,\qquad |f|\ge f_*\ \text{in }D.
\end{equation}
For suitable $F$ and $f_*\le1$, one may take a smooth source equal to one on
$\overline D$ and supported in $B_\rho$. Only the region where the
damping may vary requires a lower bound on $|f|$.

For $\sigma_1,\sigma_2\in\cA$ and $K\ge1$ put
$u_j=u_{\sigma_j}$ and $w=u_1-u_2$. Define
\begin{equation}\label{data}
 \cD(k)=\int_\Gamma\big(k^4|w|^2+k^2|\nabla w|^2\big)\dd S,
 \qquad \eps^2=\int_0^K\cD(k)\dd k .
\end{equation}
To see precisely what is measured, let $g(k)=w|_\Gamma$ and let
$\Lambda_k$ be the exterior Dirichlet-to-Neumann map for
$-\Delta-k^2+\ii k$, with normal $\nu$ pointing out of $\Om$.
Both the source and the damping contrast vanish in the exterior.
Consequently
\begin{equation}\label{dirnorm}
 \cD(k)=k^4\|g(k)\|_{L^2(\Gamma)}^2
 +k^2\big(\|\nabla_\Gamma g(k)\|_{L^2(\Gamma)}^2+
          \|\Lambda_k g(k)\|_{L^2(\Gamma)}^2\big).
\end{equation}
Here $\nabla_\Gamma$ denotes the tangential gradient. The exterior
map is well defined on these traces by the uniqueness argument in
Section~\ref{direct}. Thus the discrepancy uses Dirichlet data alone,
but it requires spatial regularity beyond an $L^2$ measurement of
the field.

For $\eps>0$ put $\ell(\eps)=\log\log(3+\eps^{-2})$ and set
$\ell(0)=+\infty$. Our main result, Theorem~\ref{main}, gives
\begin{equation}\label{preview}
 \|\sigma_1-\sigma_2\|_{L^2(D)}
 \le C\left(\eps+\frac{F}{K+\ell(\eps)}\right),\qquad K\ge 1 .
\end{equation}
At a fixed positive error tolerance the second term decreases as
$K^{-1}$. For a fixed pair of dampings the integrated discrepancy
itself can grow with $K$. At fixed bandwidth, continuation makes the
remainder tend to zero as the discrepancy tends to zero.

Unless specified otherwise, constants denoted by $C$ may depend on $R,\rho,D,\sigma_*,M,F,f_*$.
They are independent of the particular pair of dampings, $K$ and
$\eps$. Values of $C$ may change between inequalities.
We use $\langle u,v\rangle_{L^2(\R^3)}=\int_{\R^3}u\overline v\dd x$.

Section~\ref{direct} establishes uniform resolvent and energy estimates.
Section~\ref{inverse} connects the full-frequency measurement to the
initial velocity and estimates the missing frequencies. And conclusion is given in Section \ref{clu}. At in
Appendix~\ref{app}, we give the proof of the time-domain inequality for the forced wave.

\section{The direct scattering problem}\label{direct}
\subsection{The resolvent}
Put $P_\sigma(z)=-\Delta-z^2+\ii z\sigma$ on $L^2(\R^3)$ with domain
$H^2(\R^3)$. We give the resolvent argument for the damped model
of \cite{WXYZ} to specify the uniformity needed for two varying media.

\begin{lemma}[Direct problem and strip estimates]\label{reslem}
Write $\res_\sigma(z)=P_\sigma(z)^{-1}$ wherever the inverse exists.
For $k>0$, \eqref{helm}--\eqref{rad} have a unique radiating solution
$u_\sigma(k)=\res_\sigma(k)f$. For $a>0$ and $d=\sigma_*/8$, the inverse is analytic
as a bounded operator from $L^2(\R^3)$ to $H^2(\R^3)$ in a neighborhood of
\[
 S_{a,d}=\{z\in\C:|\Rea z|\ge a,\ |\Ima z|\le d\}.
\]
For some $C_a$ depending only on $a,\sigma_*,M$,
\begin{equation}\label{resbound}
 \|\res_\sigma(z)\|_{L^2(\R^3)\to H^m(\R^3)}
 \le C_a |z|^{m-1},\qquad m=0,1,2,\quad z\in S_{a,d}.
\end{equation}
The bound holds uniformly for $\sigma\in\cA$.
\end{lemma}

\begin{proof}
\emph{Invertibility.}
Under the spatial Fourier transform, $-\Delta$ is multiplication by
$|\zeta|^2$ on its maximal domain $H^2(\R^3)$ in physical space.
It is self-adjoint and closed. Since $-z^2+\ii z\sigma$ is bounded,
$P_\sigma(z)$ is closed and densely defined, with
\[
 P_\sigma(z)^*=-\Delta-\overline z^{\,2}-\ii\overline z\sigma,
 \qquad \operatorname{Dom}P_\sigma(z)^*=H^2(\R^3).
\]
Let $z=\xi+\ii\eta$, $\xi\ne0$, $|\eta|<\sigma_*/4$. Then
\begin{align*}
 \frac{\sigma_*|\xi|}{2}\|v\|_{L^2(\R^3)}^2
 &\le |\xi|\int_{\R^3}(\sigma-2\eta)|v|^2\dd x
 =|\Ima\langle P_\sigma(z)v,v\rangle_{L^2(\R^3)}|\\
 &\le\|P_\sigma(z)v\|_{L^2(\R^3)}\|v\|_{L^2(\R^3)} .
\end{align*}
The imaginary part changes sign for the adjoint, giving the same bound.
Both kernels are trivial. If $P_\sigma(z)v_n\to g$ in $L^2(\R^3)$, then
\[
 \|v_n-v_m\|_{L^2(\R^3)}\le
 \frac{2}{\sigma_*|\xi|}\|P_\sigma(z)v_n-P_\sigma(z)v_m\|_{L^2(\R^3)}
 \longrightarrow0 .
\]
Thus $v_n\to v$ in $L^2(\R^3)$. Closedness gives $v\in H^2(\R^3)$ and
$P_\sigma(z)v=g$. The range is closed and
$(\operatorname{Ran}P_\sigma(z))^\perp=\ker P_\sigma(z)^*=\{0\}$,
so the range is all of $L^2(\R^3)$.

\emph{Uniform estimates.}
For $|\xi|\ge a$ and $v=\res_\sigma(z)g$,
\begin{align*}
 |\xi|&\le |z|\le \sqrt{1+\sigma_*^2/(16a^2)}\,|\xi|,\\
 \|v\|_{L^2(\R^3)}&\le\frac{2}{\sigma_*|\xi|}\|g\|_{L^2(\R^3)}
 \le C_a|z|^{-1}\|g\|_{L^2(\R^3)},\\
 \|\Delta v\|_{L^2(\R^3)}
 &\le\|g\|_{L^2(\R^3)}+(|z|^2+M|z|)\|v\|_{L^2(\R^3)}
 \le C_a |z|\|g\|_{L^2(\R^3)} .
\end{align*}
Now \eqref{resbound} follows from $|z|\ge a$ and
\begin{align*}
 \|\nabla v\|_{L^2(\R^3)}^2
 &\le\|\Delta v\|_{L^2(\R^3)}\|v\|_{L^2(\R^3)},\\
 \|v\|_{H^2(\R^3)}&\le C(\|\Delta v\|_{L^2(\R^3)}+\|v\|_{L^2(\R^3)}).
\end{align*}

\emph{Analyticity.}
Fix $z_0$ with $\Rea z_0\ne0$ and $|\Ima z_0|<\sigma_*/4$. Set
\[
 A(z)=(P_\sigma(z)-P_\sigma(z_0))\res_\sigma(z_0)
 =(z-z_0)(\ii\sigma-z-z_0)\res_\sigma(z_0).
\]
Then $P_\sigma(z)=(I+A(z))P_\sigma(z_0)$ and
\[
 \|A(z)\|_{L^2(\R^3)\to L^2(\R^3)}
 \le\frac{2|z-z_0|(M+|z+z_0|)}{\sigma_*|\Rea z_0|}
 \longrightarrow0 \quad(z\to z_0).
\]
On a disk where this bound is at most $1/2$, the series
\[
 \res_\sigma(z)=\res_\sigma(z_0)\sum_{n=0}^\infty(-A(z))^n
\]
converges uniformly in operator norm from $L^2(\R^3)$ to $H^2(\R^3)$.
Its terms are analytic. The open set of such centers contains $S_{a,d}$.

\emph{Radiation and uniqueness.}
For real $k>0$ the solution $u=\res_\sigma(k)f$ solves
$(-\Delta-\kappa^2)u=f-\ii k(\sigma-1)u$ with compactly supported
right-hand side. Convolution with $e^{\ii\kappa|x|}/(4\pi|x|)$
gives the $L^2$ solution by the Fourier transform, hence \eqref{rad}.
Conversely, \eqref{rad} implies $u(r\theta)=o(r^{-1})$ uniformly in
unit vectors $\theta$. Indeed, integrate the radial equation
$(\partial_r-\ii\kappa)u=o(r^{-1})$ from $r_0>R$:
\[
 u(r\theta)=e^{\ii\kappa(r-r_0)}u(r_0\theta)
 +\int_{r_0}^r e^{\ii\kappa(r-s)}(\partial_s-\ii\kappa)u(s\theta)\dd s .
\]
On $[r_0,r/2]$ the integral is bounded by a constant depending on $k,u,r_0$ times $r e^{-r\Ima\kappa/2}$,
and on $[r/2,r]$ by $o(r^{-1})/\Ima\kappa$.
Then $\partial_r u=o(r^{-1})$ as well. For a homogeneous solution
Green's identity gives
\[
 k\int_{B_r}\sigma |u|^2\dd x
 =\Ima\int_{\partial B_r}\partial_r u\,\overline u\dd S\longrightarrow0 .
\]
Positivity gives uniqueness. The same argument on an exterior annulus
with zero Dirichlet trace on $\Gamma$ proves uniqueness for the map in
\eqref{dirnorm}. Existence for the traces used here follows by restriction
of the whole-space fields.
\end{proof}

\subsection{Estimates for the time derivatives}\label{sub:energy}
For $\sigma\in\cA$ consider
\begin{equation}\label{wave}
 \begin{cases}
 U_{tt}-\Delta U+\sigma U_t=0 &\text{in }\R^3\times(0,\infty),\\
 U(\cdot,0)=0,\quad U_t(\cdot,0)=f &\text{in }\R^3 .
 \end{cases}
\end{equation}
The wave group on $H^1(\R^3)\times L^2(\R^3)$ and the bounded perturbation
$(U,U_t)\mapsto(0,-\sigma U_t)$ give a unique energy solution.
We need a pointwise bound for the factor multiplying $q$ and a
space-time bound for one additional derivative of the observed traces.

\begin{lemma}\label{energy}
Write $L^p_t X=L^p((0,\infty);X)$ for $p=2,\infty$.
Uniformly for \eqref{class}--\eqref{src},
\begin{align}
 \sup_{t\ge0}\|\partial_t^2 U(t)\|_{L^\infty(\R^3)}&\le CF, \label{infty}\\
 \sum_{m=1}^2\|\partial_t^m U\|_{L^2_t H^2(\R^3)}
 +\|\partial_t^3 U\|_{L^2_t H^1(\R^3)}&\le CF. \label{energy2}
\end{align}
Here $C$ depends only on $\sigma_*$ and $M$.
\end{lemma}
\begin{proof}
First take smooth compactly supported initial data.
Since $\sigma$ is independent of time, \eqref{wave} gives
\[
 \partial_t^{m+2}U=\Delta\partial_t^m U-\sigma\partial_t^{m+1}U .
\]
At $t=0$ this yields
\begin{align*}
 \partial_t U(0)&=f, & \partial_t^2 U(0)&=-\sigma f,\\
 \partial_t^3 U(0)&=\Delta f+\sigma^2 f, &
 \partial_t^4 U(0)&=-\Delta(\sigma f)-\sigma(\Delta f+\sigma^2f).
\end{align*}
By the product rule and \eqref{class}--\eqref{src},
$\|\partial_t^m U(0)\|_{H^{4-m}(\R^3)}\le CF$ for $1\le m\le4$.
For $0\le m\le3$, test the $m$th time derivative of \eqref{wave}
against $2\partial_t^{m+1}U$ and integrate by parts in space:
\begin{align}
 &\|\partial_t^{m+1}U(t)\|_{L^2(\R^3)}^2
 +\|\nabla\partial_t^m U(t)\|_{L^2(\R^3)}^2
 +2\int_0^t\!\!\int_{\R^3}\sigma|\partial_t^{m+1}U(x,r)|^2\dd x\dd r
 \notag\\
 &\qquad=\|\partial_t^{m+1}U(0)\|_{L^2(\R^3)}^2
 +\|\nabla\partial_t^m U(0)\|_{L^2(\R^3)}^2\le CF^2 .\label{diss}
\end{align}
Since $\sigma\ge\sigma_*$, for $1\le m\le4$,
\[
 \|\partial_t^m U\|_{L^\infty_t L^2(\R^3)}
 +\|\partial_t^m U\|_{L^2_t L^2(\R^3)}\le CF .
\]
For $m=1,2$, the whole-space elliptic estimate gives
\[
 \|\partial_t^m U(t)\|_{H^2(\R^3)}
 \le C\sum_{j=m}^{m+2}\|\partial_t^j U(t)\|_{L^2(\R^3)} .
\]
Taking the $L^2$ and $L^\infty$ norms in time and using
$H^2(\R^3)\hookrightarrow L^\infty(\R^3)$ proves \eqref{infty}
and controls the sum in \eqref{energy2}.

For $b>0$, multiply the third time derivative of \eqref{wave}
by $\partial_t^3 U$ and integrate by parts in space and time:
\begin{align*}
 \int_0^b\|\nabla\partial_t^3 U\|_{L^2(\R^3)}^2\dd t
 &=\int_0^b\|\partial_t^4 U\|_{L^2(\R^3)}^2\dd t\\
 &\quad-\left[\langle\partial_t^4 U,\partial_t^3 U\rangle_{L^2(\R^3)}
 +\tfrac12\|\sqrt{\sigma}\,\partial_t^3 U\|_{L^2(\R^3)}^2\right]_0^b .
\end{align*}
By \eqref{diss} and Cauchy--Schwarz the right-hand side is bounded by
$CF^2$ independently of $b$. Letting $b\to\infty$ gives \eqref{energy2}.
Approximate $f$ in $H^3(\R^3)$ by smooth compactly supported functions.
The same estimates for differences, with $F$ replaced by the
$H^3(\R^3)$ norm of the initial velocity difference, give convergence
in the asserted spaces. Energy uniqueness identifies the limit.
\end{proof}

\section{Stability for the inverse damping problem}\label{inverse}
\subsection{From the initial velocity to the full-frequency data}
For $U_j$ as in the introduction, put
$W=U_1-U_2$. Subtracting the equations gives
\[
 (\partial_t^2-\Delta+\sigma_1\partial_t)W=-qU_{2,t},
 \qquad W(0)=W_t(0)=0.
\]
Since $U_{2,t}(0)=f$, the function $V=W_t$ satisfies
\begin{equation}\label{Veq}
 \begin{cases}
 V_{tt}-\Delta V+\sigma_1 V_t=-qU_{2,tt}
       &\text{in }\R^3\times(0,\infty),\\
 V(0)=0,\qquad V_t(0)=-qf &\text{in }\R^3 .
 \end{cases}
\end{equation}
The factor $U_{2,tt}$ is uniformly bounded by \eqref{infty}.
Theorem~\ref{obs} in Appendix~\ref{app} exploits this bound and the
initial velocity in \eqref{Veq} to show that
\begin{equation}\label{obsintro}
 \|q\|_{L^2(D)}^2
 \le C\int_0^T\!\!\int_\Gamma
        \big(|V_t|^2+|\nabla V|^2\big)\dd S\dd t
\end{equation}
for a fixed $T$ depending only on $R$. The lower bound in \eqref{src}
is used precisely in passing from the weighted initial velocity to $q$.

\begin{lemma}[Full-frequency stability]\label{full}
For $\sigma_1,\sigma_2\in\cA$ and $f$ satisfying \eqref{src},
\begin{equation}\label{fulleq}
 \|q\|_{L^2(D)}^2\le C\int_0^\infty\cD(k)\dd k .
\end{equation}
\end{lemma}
\begin{proof}
Extend all time signals by zero to $t<0$ and retain the same notation.
We use $\widehat h(k)=\int_\R e^{-\ii kt}h(t)\dd t$, extended by
Plancherel to square-integrable functions and by duality to tempered
distributions.

For $t>0$, differentiating \eqref{wave} gives
\[
 (\partial_t^2-\Delta+\sigma\partial_t)\partial_t U=0,\qquad
 \partial_t U(0+)=f,\qquad \partial_t^2 U(0+)=-\sigma f .
\]
For $\psi\in C_c^\infty(\R)$, integration by parts on $(0,\infty)$ gives
\begin{align*}
 \int_0^\infty \partial_t U\,\psi''\dd t
 &=-f\psi'(0)-\sigma f\psi(0)+\int_0^\infty\partial_t^3 U\,\psi\dd t,\\
 -\int_0^\infty\sigma\partial_t U\,\psi'\dd t
 &=\sigma f\psi(0)+\int_0^\infty\sigma\partial_t^2 U\,\psi\dd t .
\end{align*}
Adding and using the differentiated equation yields
\[
 \int_0^\infty\big[\partial_t U\,(\psi''-\sigma\psi')
 -\Delta\partial_t U\,\psi\big]\dd t=-f\psi'(0).
\]
Thus, with $\delta_0$ the Dirac mass at zero,
\[
 (\partial_t^2-\Delta+\sigma\partial_t)(\partial_t U)=f\delta_0'
 \quad\text{on }\R^3\times\R,\qquad
 P_\sigma(k)\widehat{\partial_t U}(k)=\ii kf
\]
in the sense of distributions. By \eqref{energy2},
$\widehat{\partial_t U}\in L^2(\R;H^2(\R^3))$.
Both sides of the transformed equation are locally square integrable
in $k$ with values in $L^2(\R^3)$. Lemma~\ref{reslem} therefore gives
\[
 \widehat{\partial_t U}(k)=\ii k\res_\sigma(k)f
 \quad\text{for almost every }k\ne0.
\]
Subtract the identities for $\sigma_1$ and $\sigma_2$.
Since $V(0+)=0$, differentiation of the extended $V$ produces no
Dirac mass. Spatial differentiation commutes with the time transform.
For almost every $k>0$,
\begin{equation}\label{traces}
 \widehat V=\ii k w,\qquad
 \widehat{V_t}=\ii k\widehat V=-k^2w,\qquad
 \widehat{\nabla V}=\nabla\widehat V=\ii k\nabla w .
\end{equation}
By \eqref{energy2}, $V,V_t\in L^2_t H^2(\R^3)$ and
$\nabla V\in L^2_t H^1(\R^3)$. The bounded trace maps
$H^m(\R^3)\to H^{m-1/2}(\Gamma)$, $m=1,2$, commute with the
time transform by density of finite sums of separated functions.
Plancherel and conjugate symmetry of the real signals give
\begin{align}
 \int_0^\infty\!\!\int_\Gamma (|V_t|^2+|\nabla V|^2)\dd S\dd t
 &=\frac1{2\pi}\int_\R\!\!\int_\Gamma
 (|\widehat{V_t}|^2+|\widehat{\nabla V}|^2)
 \dd S\dd k\notag\\
 &=\frac1\pi\int_0^\infty\cD(k)\dd k .\label{pars}
\end{align}
Apply \eqref{obsintro} and enlarge the time interval to $(0,\infty)$.
\end{proof}

\subsection{Continuation from a finite frequency interval}
Following the strip continuation approach of \cite{LZZ,WXYZ}, we use a fixed subinterval of the measured band.
This choice makes the constants in the continuation step independent
of $K$. With $d=\sigma_*/8$ put
\[
 S=\{z\in\C:\Rea z>1/2,\ |\Ima z|<d\}.
\]
\begin{lemma}[Continuation in a half-strip]\label{strip}
Let $p$ be analytic in $S$, continuous on $\overline S$, with
$|p|\le1$ on $\overline S$ and $|p|\le\delta$ on $(1/2,1]$,
where $0<\delta<1$. For $b=\pi/d$ and some $c>0$ depending only on $d$,
\[
 |p(k)|\le \delta^{\,c e^{-bk}},\qquad k>1.
\]
\end{lemma}
\begin{proof}
For $1/2<x<1$, $0<|y|<d$, set
\[
 H(x,y)=\sin(2\pi(x-1/2))
 \frac{\sinh(2\pi(d-|y|))}{\sinh(2\pi d)} .
\]
In each half-rectangle $H$ is harmonic, vanishes on the outer three
sides and lies in $[0,1]$ at $y=0$. Since $\log\delta<0$, the subharmonic
maximum principle gives $\log|p(x+\ii y)|\le H(x,y)\log\delta$.
In particular,
\[
 \log|p(3/4+\ii y)|\le c_0\log\delta,\qquad
 c_0=\frac{\sinh(\pi d)}{\sinh(2\pi d)},\qquad |y|\le d/2.
\]
On $3/4<x<N$, $|y|<d/2$, the harmonic function
\[
 c_0\log\delta\, e^{-b(x-3/4)}\cos(by)
 +c_0|\log\delta|e^{-b(N-3/4)}
\]
majorizes $\log|p|$ on the left side since $0\le\cos(by)\le1$,
and is nonnegative on the other three sides. Apply the maximum
principle, let $N\to\infty$ and take $y=0$, giving $c=c_0e^{3b/4}$.
\end{proof}

\begin{lemma}[Continuation of the integrated data]\label{continuation}
Let $K\ge1$ and $0<\eps<1$. Then for $L>1$,
\begin{equation}\label{Ibound}
 I(L):=\int_{1/2}^L\cD(k)\dd k
 \le C(1+L)^7\exp\big(-c e^{-bL}|\log\eps|\big).
\end{equation}
\end{lemma}
\begin{proof}
For $z$ in a neighborhood of $\overline S\cup(-\overline S)$ define $w(z)=(\res_{\sigma_1}(z)-
\res_{\sigma_2}(z))f$. Continue the primitive by
\begin{equation}\label{primitive}
 I(z)=\int_{1/2}^z\int_\Gamma
 \big(\zeta^4 w(\zeta)w(-\zeta)
 +\zeta^2\nabla w(\zeta)\cdot\nabla w(-\zeta)\big)\dd S\dd\zeta.
\end{equation}
The products are bilinear. Lemma~\ref{reslem} and continuity of the
trace maps make the integrand analytic in a neighborhood of $\overline S$.
Convexity gives path independence in $\overline S$. For $k>1/2$,
\[
 P_\sigma(-k)\overline{u_\sigma(k)}=f,\qquad
 w(-k)=\overline{w(k)},\qquad I'(k)=\cD(k).
\]
By \eqref{resbound} and the trace theorem,
\[
 \|w(\pm\zeta)\|_{L^2(\Gamma)}
 +\|\nabla w(\pm\zeta)\|_{L^2(\Gamma)}
 \le C(1+|\zeta|).
\]
Integration along the segment from $1/2$ to $z$ yields
$|I(z)|\le C(1+|z|)^7$. Since $(1+|z|)^2\le2|1+z|^2$ on $\overline S$, $p(z)=I(z)/(C_0(1+z)^7)$ is bounded
by one on $\overline S$ for a fixed $C_0\ge1$. On $(1/2,1]$ the
nonnegativity of $\cD$ gives $|p|\le\eps^2$.
Lemma~\ref{strip} proves \eqref{Ibound}.
\end{proof}

\subsection{The high-frequency tail}
Passing from $W$ to $V=W_t$ introduces a factor $k^2$ into the
squared norm of the observed traces. To bound the tail of this new
norm, we estimate one more time derivative on the observation sphere.

\begin{lemma}\label{tail}
For every $L>0$,
\begin{equation}\label{taileq}
 \int_L^\infty\cD(k)\dd k\le CF^2 L^{-2}.
\end{equation}
\end{lemma}
\begin{proof}
By \eqref{energy2}, $V_t$ and $\nabla V$ belong to
$H^1((0,\infty);H^1(\R^3))$. Their boundary traces therefore lie
in $H^1((0,\infty);L^2(\Gamma))$, and evaluation at zero commutes
with the spatial trace. Since $V_t(0)=-qf$ vanishes in a neighborhood of $\Gamma$ and
$\nabla V(0)=0$, the zero extensions of the boundary signals
$V_t|_\Gamma$ and $\nabla V|_\Gamma$ have no jump at $t=0$.
Their derivatives are the zero extensions of the corresponding traces
of $V_{tt}$ and $\nabla V_t$. By Lemma~\ref{energy} and the trace theorem,
\begin{align}
 \int_0^\infty\!\!\int_\Gamma
 (|V_{tt}|^2+|\nabla V_t|^2)\dd S\dd t
 &\le C\sum_{j=1}^2
 \left(\|\partial_t^3U_j\|_{L^2_t H^1(\R^3)}^2
      +\|\partial_t^2U_j\|_{L^2_t H^2(\R^3)}^2\right)\notag\\
 &\le CF^2. \label{moment}
\end{align}
By \eqref{traces} and Plancherel the left-hand side is
$\pi^{-1}\int_0^\infty k^2\cD(k)\dd k$. Restricting to $k>L$
proves the result.
\end{proof}

\subsection{Increasing stability and uniqueness}
\begin{theorem}[Increasing stability]\label{main}
Fix the parameters in \eqref{class}--\eqref{src}. There is a constant
$C=C(R,\rho,D,\sigma_*,M,F,f_*)$ such that for every
$\sigma_1,\sigma_2\in\cA$, every common source $f$ satisfying
\eqref{src} and every $K\ge1$, the contrast $q$ and the discrepancy $\eps$ in
\eqref{data} satisfy
\begin{equation}\label{result}
 \|\sigma_1-\sigma_2\|_{L^2(D)}^2
 \le C\left(\eps^2+\frac{F^2}{(K+\ell(\eps))^2}\right).
\end{equation}
Here $\ell(\eps)=\log\log(3+\eps^{-2})$ for $\eps>0$ and the
remainder is zero for $\eps=0$. The same estimate holds with any
positive upper bound on $\eps$ in its place. For $0<\eps<e^{-1}$,
a weaker estimate with separated factors is
\begin{equation}\label{product}
 \|\sigma_1-\sigma_2\|_{L^2(D)}^2
 \le C\left(\eps^2+\frac{F^2}{K\log|\log\eps|}\right).
\end{equation}
\end{theorem}
\begin{proof}
For any $K\ge1$, Lemmas~\ref{full} and \ref{tail} give directly
\begin{equation}\label{directbound}
 \|q\|_{L^2(D)}^2\le C(\eps^2+F^2 K^{-2}).
\end{equation}
If $\eps=0$, $I$ vanishes on $(1/2,1)$ and hence throughout $S$.
Thus $\cD=0$ for all $k>1$ as well, and \eqref{fulleq} gives $q=0$.
For $\eps$ bounded below by a fixed positive number,
$\ell(\eps)$ is bounded above. Thus $K+\ell(\eps)\le CK$ and \eqref{directbound} suffices.

It remains to consider small positive discrepancies. We choose the
continuation endpoint so that the exponential in \eqref{Ibound}
dominates the polynomial prefactor. Write $E=|\log\eps|$ and
$L_0=(2b)^{-1}\log E$, with $b$ from Lemma~\ref{continuation}.
For $E\ge 2$,
\[
 2E\le\log(3+e^{2E})\le 3E,\qquad
 2bL_0+\log2\le\ell(\eps)\le 2bL_0+\log3.
\]
Take $\eps$ small enough that $L_0>1$.
If $K\ge L_0$, then $K+\ell(\eps)\le CK$ and
\eqref{directbound} proves \eqref{result}. If $K<L_0$, use
$e^{-bL_0}E=\sqrt E$ in \eqref{Ibound} to obtain
\[
 \int_K^{L_0}\cD(k)\dd k\le I(L_0)
 \le C(1+L_0)^7 e^{-c\sqrt E}\le C L_0^{-2}.
\]
The last bound uses $\sqrt E=e^{bL_0}$ and
$\sup_{x\ge1}x^2(1+x)^7\exp(-ce^{bx})<\infty$.
Adding the measured part and applying Lemma~\ref{tail} above $L_0$
gives $\|q\|_{L^2(D)}^2\le C(\eps^2+F^2L_0^{-2})$.
Now $K+\ell(\eps)\le C L_0$, which proves \eqref{result}.
The assertion for an upper bound follows because the right-hand
side of \eqref{result} is nondecreasing in $\eps$.
Finally $(K+\ell(\eps))^2\ge4K\ell(\eps)$ and
$\ell(\eps)\ge\log|\log\eps|$ in the range of \eqref{product}.
\end{proof}

\begin{corollary}\label{uniq}
If the Dirichlet traces agree on $\Gamma$ for every $k$ in a nonempty
open subinterval of $(0,\infty)$, then $\sigma_1=\sigma_2$.
\end{corollary}
\begin{proof}
The $H^{3/2}(\Gamma)$-valued trace is real analytic on $(0,\infty)$
by Lemma~\ref{reslem} with arbitrary $a>0$. Equality therefore extends
to every positive $k$. Exterior uniqueness gives equality of the
normal derivatives, and \eqref{fulleq} finishes the proof.
\end{proof}

\begin{remark}[Source condition and frequency range]
Theorem~\ref{obs} uses the lower bound in \eqref{src} through
\[
 \int_\Om e^{2s\ph(x,0)}|V_t(x,0)|^2\dd x
 =\int_D e^{2s\ph(x,0)}|qf|^2\dd x
 \ge f_*^2\int_D e^{2s\ph(x,0)}|q|^2\dd x ,
\]
where $\ph$ is defined in \eqref{weight}. If $qf=0$ for a nonzero
contrast, this argument gives no control of the forcing in \eqref{Veq}.
This observation alone does not imply nonuniqueness.

Corollary~\ref{uniq} uses exact data on any open interval.
For \eqref{result}, Lemma~\ref{continuation} propagates smallness from
$(1/2,1]$, while \eqref{directbound} uses the full integral over $(0,K)$.
The rate therefore concerns the weighted error \eqref{data}.
\end{remark}
\section{Conclusion}\label{clu}

In this paper, we have established an increasing stability estimate
for the inverse problem of determining a spatially varying damping
coefficient in the three-dimensional Helmholtz equation from
multifrequency boundary measurements generated by a single known
source. The stability estimate consists of a Lipschitz-type data
discrepancy and a logarithmic remainder that decreases as the upper
bound of the frequency interval increases. The uniqueness of the
damping coefficient from measurements over an arbitrary nonempty
open frequency interval is also established.

The main difficulty lies in the presence of the unknown damping
contrast in both the initial velocity and the forcing term of the
associated time-domain problem. This difficulty is overcome by
establishing a Carleman estimate with an initial trace, which
enables us to absorb the forcing term and derive a full-frequency
stability estimate. A quantitative analytic continuation argument,
together with a high-frequency tail estimate, then yields the
desired increasing stability estimate.

Several interesting problems remain open. One direction is to
relax the nonvanishing assumption on the source in the region
where the damping coefficient is unknown. Another challenging
problem is to establish increasing stability estimates for the
simultaneous recovery of the source and the damping coefficient
from multifrequency boundary measurements.

\appendix
\section{A time-domain estimate for the damping contrast}\label{app}
The weight in \cite[Appendix A]{WXYZ} peaks at an interior time.
For \eqref{Veq} we place its time maximum at $t=0$ to compare the
forcing with $V_t(0)$. All lateral traces are retained.

\subsection{A Carleman estimate with an initial trace}
Choose $x_0$ with $|x_0|=R+1$, set $B=2R+1$ and write $r=|x-x_0|$ in this appendix,
so $1\le r\le B$ on $\overline\Om$. Fix
\begin{equation}\label{weight}
 \beta=(16 B^2)^{-1},\qquad T=2B/\sqrt\beta,\qquad
 \ph(x,t)=r^2-\beta t^2,\qquad \ph_0(x)=r^2 .
\end{equation}
Then $\beta^2T^2=1/4$ and $\ph\le-5B^2/4$ for $3T/4\le t\le T$.
Write $Q=\Om\times(0,T)$, $\Sig=\Gamma\times(0,T)$,
$\Box=\partial_t^2-\Delta$ and $P=\Box+\sigma_1\partial_t$.
In this appendix volume and surface integrals use $\dd x\dd t$
and $\dd S\dd t$, respectively. Define
\[
 \cB_s(v)=s\int_\Sig e^{2s\ph}
 \big(|v_t|^2+|\nabla v|^2+s^2|v|^2\big).
\]

\begin{lemma}\label{carl}
Let $v\in H^2(Q)$ be real-valued, with $v(\cdot,0)=0$ and
$v=0$ near $t=T$. There are $s_0\ge1$ and $C>0$ depending only
on $R$ and $M$ such that for $s\ge s_0$,
\begin{align}
 &\sqrt{s}\int_\Om e^{2s\ph_0}|v_t(x,0)|^2\dd x
 +s\int_Q e^{2s\ph}\big(|v_t|^2+|\nabla v|^2+s^2|v|^2\big)
 \notag\\
 &\hspace{28mm}\le C\left(\int_Q e^{2s\ph}|Pv|^2+\cB_s(v)\right).
 \label{carleman}
\end{align}
No lateral boundary condition is imposed on $v$.
\end{lemma}
\begin{proof}
\emph{Conjugation.}
First take smooth $v$. Write $(u,w)_Q=\int_Q uw$ for real functions and set
\[
 y=e^{s\ph}v,\qquad X=\ph_t\partial_t-\nabla\ph\cdot\nabla,\qquad
 A=\ph_t^2-|\nabla\ph|^2=4(\beta^2t^2-r^2).
\]
Since $\Box\ph=-2\beta-6$, the product rule gives
\begin{align*}
 e^{s\ph}\Box v&=\Box y-2sXy+s^2Ay-s(\Box\ph)y\\
 &=P_1y+P_2y+2s(1+\beta)y,\\
 P_1y&=\Box y+s^2Ay,\qquad P_2y=-2sXy+4sy .
\end{align*}
The term $4sy$ balances the two derivative coefficients below.
At $t=0$, $y=\nabla y=\ph_t=0$. Near $T$, $y=0$.
In particular the divergence theorem gives, for smooth $h$,
\[
 \int_Q Xh=-\int_Q(\Box\ph)h-\int_\Sig(\partial_\nu\ph)h
 \qquad\text{if } h(\cdot,T)=0.
\]

\emph{The four cross terms.}
Using $\nabla\ph_t=0$ and $\nabla^2\ph=2I$, we obtain
\[
 (Xy)_t=Xy_t+\ph_{tt}y_t,\qquad
 \nabla(Xy)=X(\nabla y)-2\nabla y
\]
with $X$ applied componentwise. Since $Xy=0$ at $t=0,T$,
\begin{align*}
 (\Box y,Xy)_Q
 &=-\int_Q y_t(Xy)_t+\int_Q\nabla y\cdot\nabla(Xy)
    -\int_\Sig(\partial_\nu y)Xy\\
 &=-\frac12\int_Q X(y_t^2-|\nabla y|^2)
   -\int_Q(\ph_{tt}y_t^2+2|\nabla y|^2)-\int_\Sig(\partial_\nu y)Xy .
\end{align*}
Substituting $\ph_{tt}=-2\beta$ into the divergence identity gives
\begin{align*}
 -4s(\Box y,Xy)_Q
 &=4s\int_Q\big((3-\beta)y_t^2-(1+\beta)|\nabla y|^2\big)\\
 &\quad+4s\int_\Sig(\partial_\nu y)Xy
 -2s\int_\Sig(\partial_\nu\ph)(y_t^2-|\nabla y|^2),\\
 8s(\Box y,y)_Q
 &=8s\int_Q(|\nabla y|^2-y_t^2)-8s\int_\Sig y\partial_\nu y .
\end{align*}
For the two products involving $A$, use
$2AyXy=X(Ay^2)-(XA)y^2$ to find
\begin{align*}
 -4s^3(Ay,Xy)_Q
 &=2s^3\int_Q(XA+A\Box\ph)y^2+2s^3\int_\Sig A(\partial_\nu\ph)y^2,\\
 8s^3(Ay,y)_Q&=8s^3\int_Q Ay^2 .
\end{align*}
Adding the four identities yields
\begin{align}
 2(P_1y,P_2y)_Q
 &=4s(1-\beta)\int_Q(y_t^2+|\nabla y|^2)\notag\\
 &\quad+2s^3\int_Q\big(XA+(\Box\ph+4)A\big)y^2
 +\mathcal R_\Sig ,\label{cross}\\
 \mathcal R_\Sig
 &=2s\int_\Sig\big[2(\partial_\nu y)Xy
 -(\partial_\nu\ph)(y_t^2-|\nabla y|^2)-4y\partial_\nu y\big]\notag\\
 &\quad+2s^3\int_\Sig A(\partial_\nu\ph)y^2 .\notag
\end{align}
For $s\ge1$, boundedness of the weight derivatives and $2|ab|\le a^2+b^2$ give
\[
 |\mathcal R_\Sig|\le C s\int_\Sig(y_t^2+|\nabla y|^2+s^2y^2)
 \le C\cB_s(v),
\]
since $y_t=e^{s\ph}(v_t+s\ph_t v)$ and
$\nabla y=e^{s\ph}(\nabla v+sv\nabla\ph)$.

\emph{Positivity and absorption.}
By \eqref{weight}, $r\ge1$, $\beta\le1/16$ and $\beta^2t^2\le1/4$. Hence
\begin{align*}
 XA&=16r^2-16\beta^3t^2,\\
 XA+(\Box\ph+4)A
 &=8\big((3+\beta)r^2-(1+3\beta)\beta^2t^2\big)
 \ge 8\big(3+\beta-(1+3\beta)/4\big)\ge16 .
\end{align*}
Expand the square, discard $\|P_2y\|_{L^2(Q)}^2$, and use \eqref{cross}:
\begin{align*}
 &\|P_1y\|_{L^2(Q)}^2+3s\int_Q(y_t^2+|\nabla y|^2)+32s^3\int_Q y^2\\
 &\qquad\le\|P_1y+P_2y\|_{L^2(Q)}^2+C\cB_s(v).
\end{align*}
Since $|\ph_t|\le1$ and $2(1+\beta)\le3$,
\begin{align*}
 P_1y+P_2y&=e^{s\ph}Pv-\sigma_1 y_t+s(\sigma_1\ph_t-2(1+\beta))y,\\
 \|P_1y+P_2y\|_{L^2(Q)}^2
 &\le3\int_Q e^{2s\ph}|Pv|^2+3M^2\int_Q y_t^2
       +3(M+3)^2s^2\int_Q y^2 .
\end{align*}
Take $s\ge s_0=3(M+3)^2$. The last two coefficients are bounded by
$s$ and $s^3$, respectively. Subtraction yields
\begin{equation}\label{bulk}
 \|P_1y\|_{L^2(Q)}^2+s\int_Q(y_t^2+|\nabla y|^2+s^2y^2)
 \le C\left(\int_Q e^{2s\ph}|Pv|^2+\cB_s(v)\right).
\end{equation}

\emph{Initial velocity.}
Integration by parts in each term of $2(P_1y,y_t)_Q$ gives
\begin{align*}
 2(y_{tt},y_t)_Q&=\left[\int_\Om y_t^2\dd x\right]_0^T
 =-\int_\Om |y_t(x,0)|^2\dd x,\\
 -2(\Delta y,y_t)_Q&=\left[\int_\Om|\nabla y|^2\dd x\right]_0^T
 -2\int_\Sig(\partial_\nu y)y_t=-2\int_\Sig(\partial_\nu y)y_t,\\
 2s^2(Ay,y_t)_Q&=s^2\left[\int_\Om Ay^2\dd x\right]_0^T
 -s^2\int_Q A_t y^2=-s^2\int_Q A_t y^2 .
\end{align*}
Consequently
\[
 \int_\Om |y_t(x,0)|^2\dd x
 =-2(P_1y,y_t)_Q-2\int_\Sig(\partial_\nu y)y_t-s^2\int_Q A_t y^2 .
\]
Multiply by $\sqrt s$. Since $A_t=8\beta^2t\ge0$, the last term is
nonpositive. For the others,
\begin{align*}
 2\sqrt s\,|(P_1y,y_t)_Q|&\le\|P_1y\|_{L^2(Q)}^2+s\|y_t\|_{L^2(Q)}^2,\\
 2\sqrt s\int_\Sig|(\partial_\nu y)y_t|
 &\le s\int_\Sig(|\nabla y|^2+y_t^2)\le C\cB_s(v).
\end{align*}
Use \eqref{bulk}, $y_t(x,0)=e^{s\ph_0}v_t(x,0)$ and
\[
 e^{2s\ph}(|v_t|^2+|\nabla v|^2)
 =|y_t-s\ph_t y|^2+|\nabla y-sy\nabla\ph|^2
 \le C(y_t^2+|\nabla y|^2+s^2y^2)
\]
to obtain \eqref{carleman}. For $v\in H^2(Q)$, extend in space by
a Sobolev extension operator, oddly across $t=0$ and by zero near $T$.
The odd extension is $H^2$ across zero since the displacement vanishes
and the first time derivatives agree. Mollification with an even time
kernel preserves zero displacement and, for small radii, vanishing near
$T$. Pass to the limit in $H^2(Q)$ using continuity of the traces.
\end{proof}

\subsection{Absorption of the forcing term}
\begin{theorem}[Observability estimate for the damping contrast]\label{obs}
For $V$ given by \eqref{Veq} and $T$ fixed in \eqref{weight},
\begin{equation}\label{obsfinal}
 \|q\|_{L^2(D)}^2\le C\int_\Sig (|V_t|^2+|\nabla V|^2).
\end{equation}
The constant is uniform for \eqref{class}--\eqref{src}.
\end{theorem}
\begin{proof}
\emph{Energy bound for the cutoff error.}
Test \eqref{Veq} against $2V_t$ on $\R^3$. Using
$2|qU_{2,tt}V_t|\le\sigma_*|V_t|^2+\sigma_*^{-1}|qU_{2,tt}|^2$ gives
\begin{align*}
 &\frac{\mathrm d}{\mathrm dt}\big(\|V_t\|_{L^2(\R^3)}^2+
       \|\nabla V\|_{L^2(\R^3)}^2\big)
 +2\int_{\R^3}\sigma_1|V_t|^2\dd x
 =-2\int_D qU_{2,tt}V_t\dd x,\\
 &\|V_t(t)\|_{L^2(\R^3)}^2+\|\nabla V(t)\|_{L^2(\R^3)}^2
 \le\left(\|f\|_{L^\infty(D)}^2+
 \frac{T}{\sigma_*}\|U_{2,tt}\|_{L^\infty(Q)}^2\right)\|q\|_{L^2(D)}^2
 \quad(0\le t\le T).
\end{align*}
Use \eqref{src}, Sobolev embedding, \eqref{infty} and
$\|V(t)\|_{L^2(\R^3)}\le\int_0^t\|V_t(r)\|_{L^2(\R^3)}\dd r$ to obtain
\begin{equation}\label{cheap}
 \sup_{0\le t\le T}\big(\|V(t)\|_{H^1(\R^3)}
              +\|V_t(t)\|_{L^2(\R^3)}\big)\le C\|q\|_{L^2(D)}.
\end{equation}

\emph{Weighted estimates.}
Choose $\chi\in C^\infty([0,T])$ equal to one on $[0,3T/4]$ and
zero near $T$, with $0\le\chi\le1$. By \eqref{energy2}, $V,V_t\in L^2_t H^2(\R^3)$
and $V_{tt}\in L^2_t H^1(\R^3)$. Thus $v=\chi V\in H^2(Q)$,
$v(0)=0$, and the product rule gives
\begin{equation}\label{cutoff}
 Pv=-\chi qU_{2,tt}+2\chi' V_t+(\chi''+\sigma_1\chi')V,
 \qquad v_t(0)=-qf .
\end{equation}
Set $J_s=\int_D e^{2s\ph_0}|q|^2\dd x$. The initial term on the
left of \eqref{carleman} is at least $\sqrt s\, f_*^2 J_s$.
On the right, the first term of \eqref{cutoff} satisfies
\begin{align}
 \int_Q e^{2s\ph}|\chi qU_{2,tt}|^2
 &\le \|U_{2,tt}\|_{L^\infty(Q)}^2 J_s
       \int_0^T e^{-2s\beta t^2}\dd t
 \le C s^{-1/2}J_s . \label{gain}
\end{align}
Here $\int_0^\infty e^{-2s\beta t^2}\dd t=\sqrt{\pi}/(2\sqrt{2s\beta})$.
On the support of $\chi'$ and $\chi''$,
$\ph\le B^2-9\beta T^2/16=-5B^2/4$. Hence \eqref{cheap} gives
\begin{align*}
 &\int_Q e^{2s\ph}|2\chi'V_t+(\chi''+\sigma_1\chi')V|^2\\
 &\quad\le C e^{-5sB^2/2}\int_{3T/4}^T\int_\Om (|V_t|^2+|V|^2)\dd x\dd t
 \le C e^{-5sB^2/2}\|q\|_{L^2(D)}^2 .
\end{align*}

\emph{Absorption and boundary terms.}
Since $\ph_0\ge1$, $\|q\|_{L^2(D)}^2\le e^{-2s}J_s$.
Combining \eqref{carleman}, \eqref{cutoff}, \eqref{gain} and the cutoff bound gives
\[
 \sqrt s\, f_*^2 J_s\le
 C\big(s^{-1/2}+e^{-5sB^2/2}\big)J_s+C\cB_s(\chi V).
\]
Choose $s\ge s_0$ once and for all so that
\[
 C\big(s^{-1}+s^{-1/2}e^{-5sB^2/2}\big)\le f_*^2/2 .
\]
This choice depends only on the a priori parameters. Absorbing the
volume terms leaves $\sqrt{s}\,f_*^2 J_s/2\le C\cB_s(\chi V)$.
Since $\ph_0\ge1$ and $e^{2s\ph}\le e^{2sB^2}$, expanding
$(\chi V)_t$ now gives
\[
 \|q\|_{L^2(D)}^2\le C\int_\Sig
 (|V_t|^2+|\nabla V|^2+|V|^2).
\]
For almost every $x\in\Gamma$, $V(x,0)=0$ and
\[
 |V(x,t)|^2\le t\int_0^t |V_t(x,r)|^2\dd r,\qquad
 \int_\Sig |V|^2\le\frac{T^2}{2}\int_\Sig |V_t|^2 .
\]
This proves \eqref{obsfinal}.
\end{proof}

\end{document}